\documentclass[11pt]{article}
\usepackage{amsmath,amsfonts,mathrsfs,amssymb,amsthm}
\DeclareFontFamily{U}{rsfs}{\skewchar\font127 }
\DeclareFontShape{U}{rsfs}{m}{n}{<-> s * rsfs10}{}
\usepackage{newtxtext,newtxmath}
\usepackage[hidelinks,linktoc=all]{hyperref}

\newtheorem{Theo}{Theorem}[section]
\newtheorem{Prop}[Theo]{Proposition}
\newtheorem{Lem}[Theo]{Lemma}
\newtheorem{Koro}[Theo]{Corollary}
\theoremstyle{definition}
\newtheorem{Rem}[Theo]{Remark}
\newtheorem{Exm}[Theo]{Example}

\DeclareMathOperator{\add}{add}
\DeclareMathOperator{\gd}{gldim}
\DeclareMathOperator{\End}{End}
\DeclareMathOperator{\rad}{rad}
\DeclareMathOperator{\pd}{pdim}
\newcommand{\cpx}[1]{#1^{\bullet}}
\newcommand{\Db}[1]{{\mathscr D}^b(#1)}
\newcommand{\Kb}[1]{{\mathscr K}^b(#1)}
\newcommand{\opp}{^{\rm op}}
\DeclareMathOperator{\Hom}{Hom}
\newcommand{\lra}{\longrightarrow}

\newtheorem{Defn}[Theo]{Definition}
\newcommand{\Mod}[1]{\mathop{\rm mod}\nolimits\,#1}
\newcommand{\St}[1]{\underline{\mathrm{mod}}\,{#1}}
\newcommand{\proj}[1]{\mathop{\rm proj}\nolimits\,#1}
\newcommand{\ddell}{\mathrm{ddell}}
\newcommand{\dell}{\mathrm{dell}}
\newcommand{\gddell}{\mathrm{gddell}}
\newcommand{\simeqs}{\simeq_{\rm st}}
\newcommand{\summ}{\mathrel{\mid_{\rm st}}}

\DeclareMathOperator{\Ext}{Ext}
\DeclareMathOperator{\Findim}{Findim}
\newcommand{\Dsg}[1]{\mathscr D_{\rm sg}(#1)}
\newcommand{\topic}[1]{\par\addvspace{.65\baselineskip}\noindent\textbf{#1.}\enspace\ignorespaces}

\newcommand{\arx}[1]{\href{https://arxiv.org/abs/#1}{\mbox{arXiv:#1}}}
\hypersetup{pdftitle={Finiteness of k-derived delooping levels and its invariance},pdfauthor={Liang Chen, Hongxing Chen, Jiaqun Wei},
 pdfsubject={Derived delooping levels, finiteness in every degree, invariance under derived and singular equivalences}}
\DeclareMathOperator{\Tor}{Tor}
\DeclareMathOperator{\Gproj}{Gproj}
\newcommand{\T}{\mathcal T}

\begin{document}
{\Large\bfseries
\begin{center}
Finiteness of $k$-derived delooping levels and its invariance
\end{center}}

\vspace{0.4em}
\begin{center}
{\large Liang Chen$^{1}$ \quad Jiaqun Wei$^{2}$}\\[0.9em]
{\small $^{1}$School of Mathematical Sciences, Capital Normal University, Beijing 100048, P.~R.~China}\\
{\small $^{2}$School of Mathematical Sciences, Zhejiang Normal University, Jinhua 321004, Zhejiang, P.~R.~China}\\[0.7em]
{\small E-mail addresses: 2210501003@cnu.edu.cn (L.~Chen), weijiaqun5479@zjnu.edu.cn (J.~Wei)}
\end{center}

\renewcommand{\thefootnote}{\alph{footnote}}
\setcounter{footnote}{-1}
\setcounter{footnote}{-1}
\begin{abstract}
Let $A$ be an Artin algebra. Based on G\'elinas' delooping levels, Guo and Igusa introduced
$k$-derived delooping levels for each integer $k\ge1$, and proved that
the finitistic dimension of $A\opp$ is bounded above by the $k$-derived delooping level of $A$. In this
paper, we show that the finiteness of the $k$-derived delooping level
of $A$ is independent of $k$. We prove that there need not be a uniform
bound for the $k$-derived delooping levels of a fixed algebra $A$ over all
$k$. As
applications, we obtain that derived equivalences of Artin algebras,
and singular equivalences of Morita type with level between
finite-dimensional algebras, preserve the finiteness of $k$-derived
delooping levels for each $k$.
\end{abstract}

\section{Introduction}\label{sec:intro}

The finitistic dimension of an Artin algebra $A$, denoted by
$\Findim(A)$, is the supremum of the finite projective dimensions of all
left $A$-modules. The finitistic dimension conjecture asserts that it is
finite for every Artin algebra. This conjecture implies many classical
homological conjectures, such as the Wakamatsu tilting conjecture and
the Gorenstein conjecture. However, the counterexample in
\cite[Theorem~1.1]{FDC} shows that the finitistic dimension can be
infinite even for a finite-dimensional algebra over $\mathbb C$. Criteria
for the finiteness of the
finitistic dimension are therefore of interest.

The (derived) delooping levels provide such criteria. The delooping
level $\dell(A)$, introduced by G\'elinas \cite{Ge}, bounds the
finitistic dimension of the opposite algebra of $A$ from above. Guo and Igusa
\cite{GI} refined this bound by introducing the derived delooping level
$\ddell(A)$, and proved that (see \cite[Theorem~1.1]{Guo})
\[
 \Findim(A\opp)\leq \ddell(A)\leq \dell(A).
\]

Guo and Igusa \cite{GI} introduced delooping levels of a degree $k$ for
each integer $k\geq 1$ as well. The $1$-derived delooping level is just
$\ddell(A)$. For each integer $k\geq 1$, let $d_k(A)$ and $g_k(A)$
denote the $k$-derived delooping level and the global $k$-derived
delooping level of the Artin algebra $A$, respectively
(Definition~\ref{def:res}). These invariants satisfy
$d_k(A)\leq d_{k+1}(A)$. Since $d_1(A)\le d_k(A)$ and
$\Findim(A\opp)\le d_1(A)$, each $k$-derived delooping level is also an
upper bound for the finitistic dimension of $A\opp$.

Our first main result may be surprising: the finiteness of $d_1(A)$ alone forces that of every $d_k(A)$. 



\begin{Theo}\label{main:raise}
Let $A$ be an Artin algebra. Then the following are equivalent.

$(1)$ $d_1(A)<\infty$.

$(2)$ $d_k(A)<\infty$ for some~/~all integer $k\ge 1$.

$(3)$ $g_k(A)<\infty$ for some~/~all integer $k\ge 1$.

Moreover, $g_k(A)+1\leq (g_1(A)+1)(g_1(A)+2)^{k-1}$ for every integer $k\geq1$.
\end{Theo}

Can one bound $g_k(A)$ independently of the degree $k$ for a fixed
algebra $A$? Equivalently, by Theorem~\ref{main:raise}, is
$\sup_{k\geq1}g_k(A)$ finite provided
that $\ddell(A)<\infty$? This is a finitistic-type question for derived
delooping levels. The next theorem answers it negatively in general.

\begin{Theo}[see Theorem~\ref{theo:general}]\label{main:nonuniform}
Let $K$ be a field containing an element of infinite multiplicative order.
There exists a finite-dimensional $K$-algebra $A$ such that $\dell(A)=\ddell(A)=0$ and
\[
 \left\lfloor k/2\right\rfloor 
 \leq d_k(A)\leq g_k(A)\leq h^k-1
 \qquad(k\geq1),
\]
where $h$ is the Loewy length of $A$.
\end{Theo}

The example in the proof of Theorem~\ref{main:nonuniform} relies on the
results in \cite{HC}, which stem from the counterexamples to
Tachikawa's second conjecture in \cite{OAI}.

A natural question is whether the (derived) delooping levels are derived
invariants. That is, if two Artin algebras $A$ and $B$ are derived
equivalent, do we have $\dell(A)=\dell(B)$, $\ddell(A)=\ddell(B)$ and
$d_k(A)=d_k(B)$? Such questions were considered in \cite{XiZhang,Ch,WWC}.
In \cite{XiZhang}, Xi and Zhang gave examples showing that a derived
equivalence need not preserve the value of $\dell$. Chen \cite{Ch}
further gave an example where a derived equivalence does not preserve
the finiteness of $\dell$. In \cite{WWC}, the authors proved that the
finiteness of $d_{k+w}(A)$ implies the finiteness of $d_k(B)$ if
$A$ and $B$ are derived equivalent, where $w$ is the width of the
associated tilting complex.

Theorem~\ref{main:equiv}(1)
gives a complete answer to this question for each degree $k\geq1$. Moreover, we show that this is also the case for singular equivalences of Morita type with level in Theorem~\ref{main:equiv}(2).

\begin{Theo}[see Theorems~\ref{th:der} and~\ref{th:sing}]\label{main:equiv}
Suppose that one of the following conditions holds.

$(1)$ $A$ and $B$ are Artin algebras such that $A$ and $B$ are derived equivalent.

$(2)$ $A$ and $B$ are finite-dimensional algebras over a common field and there is a singular equivalence of Morita type with level between them.

Then $d_k(A)<\infty$ if and only if $d_k(B)<\infty$, for every integer $k\geq1$.
\end{Theo}

The paper is organized as follows. In Section~\ref{sec:pre} we collect
the preliminaries on (derived) delooping levels, on derived equivalences,
on singular equivalences of Morita type with level and on stable
categories of Gorenstein projective modules. In
Section~\ref{sec:raise} we bound the level of a higher degree through
that of a lower degree, and prove Theorem~\ref{main:raise}. In
Section~\ref{sec:failure} we construct triangular matrix algebras that
give Theorem~\ref{main:nonuniform}. In Section~\ref{sec:compare} we
compare stable functors arising from derived equivalences and from
singular equivalences of Morita type with level, and prove
Theorem~\ref{main:equiv}.

\section{Preliminaries}\label{sec:pre}

Throughout, a module is a finitely generated right module unless the
contrary is said, and $\Mod A$ denotes the category of such modules
over $A$. For an Artin algebra $A$, let $\proj A$ be the full subcategory of
projectives in $\Mod A$ and $\St A$ the stable category modulo maps
through $\proj A$. For $X\in\Mod A$, let $\Omega_A X$ be the kernel
of a projective cover of $X$. This defines the syzygy functor on
$\St A$. We put $\Omega_A^0 X=X$
and often omit the subscript $A$. Write $\pd_A X$, $\gd A$ and
$\rad A$ for the projective dimension of $X$, the global dimension
of $A$ and the Jacobson radical of $A$, respectively.

For $X,Y\in\Mod A$, write $X\simeqs Y$ if $X$ and $Y$ are isomorphic
in $\St A$ and $X\summ Y$ if there is a split monomorphism
from $X$ to $Y$ in $\St A$. Equivalently, $X\summ Y$ means that $X$ is a
direct summand of $Y\oplus P$ for some $P\in\proj A$. Indeed, if
$1_X-g\circ f=v\circ u$ with $f:X\to Y$, $g:Y\to X$, $u:X\to P$ and
$v:P\to X$, then $(f,u)^{\rm t}$ has retraction $(g,v)$. The converse
follows by passing to $\St A$. By Krull--Schmidt, $X\simeqs Y$ if
and only if $X$ and $Y$ become isomorphic after adding projective summands.
For a right $A$-module $U$, we denote by $\add U$ the full subcategory of
summands of finite direct sums of copies of $U$.

\topic{Delooping levels}
We use the definitions of Guo and Igusa \cite[Definitions~2.5 and~2.22]{GI} in the form given
by Wei, Wu and Cao \cite[Definition~3.7 and Lemma~3.8]{WWC}. Throughout,
$k$ is a positive integer.

\begin{Defn}\label{def:res}
Let $X\in\Mod A$.
\begin{enumerate}
\item The \emph{$k$-delooping level} of $X$ is
\[
 k\text{-}\dell_A(X)=
 \inf\{a\geq0\mid \Omega^a X\summ\Omega^{a+k}L
                   \text{ for some }L\in\Mod A\}.
\]
\item For an integer $m\geq0$, a \emph{resolution of $X$ in degree $k$
of length $m$} is an exact sequence in $\Mod A$
\[
 0\lra D_m\lra D_{m-1}\lra\cdots\lra D_0\lra X\lra0
\]
such that, for each $0\leq i\leq m$, there is an $L_i\in\Mod A$ with
\[
              \Omega^{m-i}D_i\summ\Omega^{m+k}L_i .
\]
The \emph{$k$-derived delooping level} $\delta_k^A(X)=k\text{-}\ddell_A(X)$
is the least such $m$, or $\infty$ if no such resolution exists. The modules $L_i$ are called \emph{witnesses}.
\item The \emph{$k$-derived delooping level} of $A$ and its
\emph{global $k$-derived delooping level} are, respectively,
\[
 d_k(A)=k\text{-}\ddell(A)=\sup_{S\ {\rm simple}}\delta_k^A(S),
 \qquad
 g_k(A)=k\text{-}\gddell(A)=\sup_{X\in\Mod A}\delta_k^A(X),
\]
where $S$ runs through the simple right $A$-modules. The global
invariant $g_k(A)$ was defined in \cite[Definition~4.13]{WWC}.
\end{enumerate}
\end{Defn}

In degree one we omit the prefix. Thus $\ddell(A)=d_1(A)$ and
$\dell(A)=\sup_{S\ {\rm simple}}\dell_A(S)$. We often write
$\delta_k(X)$ for $\delta_k^A(X)$.

A resolution of length $a$ in degree $k$ is also one of length $m>a$ in
degree $k$, after appending $m-a$ zero terms on the left. We use this
without further mention.


\topic{Gorenstein projective modules and complete resolutions}
Let $\Lambda$ be a finite-dimensional $K$-algebra, and let $\Gproj\Lambda$ be
the full subcategory of finitely generated \emph{left} $\Lambda$-modules which
are Gorenstein projective. We write $\T=\underline{\Gproj}\,\Lambda$ for its
stable category, $\T(X,Y)$ for stable morphisms and $[1]$ for the suspension.
For a module $G$ let $\Omega_\Lambda G$ be the kernel of a projective cover,
and, when $G$ is Gorenstein projective, let $\Omega^{-1}_\Lambda G$ be the
cokernel of a monomorphism from $G$ into a projective module.

\begin{Defn}\label{def:gp}
A complex
$\mathbf P=\cdots\to P^{-1}\xrightarrow{d^{-1}}P^0\xrightarrow{d^0}P^1\to\cdots$
of finitely generated projective left $\Lambda$-modules is \emph{totally
acyclic} if it is exact and $\Hom_\Lambda(\mathbf P,\Lambda)$ is exact. A
module $G$ is \emph{Gorenstein projective} if $G\simeq\ker d^0$ for some
totally acyclic $\mathbf P$. Such a $\mathbf P$ is a \emph{complete projective
resolution} of $G$, and $\ker d^i$ is Gorenstein projective for every
$i\in\mathbb Z$.
\end{Defn}

The following facts are standard \cite{EJ}. First, $\Gproj\Lambda$ is closed
under finite direct sums, direct summands, extensions, and kernels of
epimorphisms between its objects. In particular $\Omega_\Lambda G$ and
$\Omega^{-1}_\Lambda G$ are Gorenstein projective whenever $G$ is. Second, with the
projective modules as projective-injectives, $\Gproj\Lambda$ is a Frobenius
category, so $\T$ is triangulated and a short exact sequence in
$\Gproj\Lambda$ is a triangle in $\T$. The functors $\Omega_\Lambda$ and
$\Omega^{-1}_\Lambda$ are inverse equivalences of $\T$, so
$\Omega^{-1}_\Lambda$ implements the suspension $[1]$ and $\Omega_\Lambda$
implements its inverse $[-1]$. Third, $\T(X,Y[i])\simeq\Ext_\Lambda^i(X,Y)$
for $X,Y\in\Gproj\Lambda$ and $i>0$. For $i=1$ this says that every class in
$\Ext_\Lambda^1(X,Y)$ is realized by a short exact sequence $0\to Y\to Z\to
X\to0$ with $Z$ Gorenstein projective, which is the closure under extensions
of $\Gproj\Lambda$. The case $i>1$ follows by iterating this.

\topic{Derived equivalences}
Let $\Db A$ be the bounded derived category of $\Mod A$, and let
$\Kb{\proj A}$ be the bounded homotopy category of $\proj A$. We regard
$\Kb{\proj A}$ as the full subcategory of perfect complexes in $\Db A$.
We use cochain complexes with $(\cpx X[1])^i=X^{i+1}$. The algebras $A$
and $B$ are \emph{derived equivalent} if there is a triangle
equivalence $\Db A\to\Db B$.

A \emph{tilting complex} over $A$ is a bounded complex $\cpx T$ of
projective right $A$-modules with $\Hom_{\Db A}(\cpx T,\cpx T[i])=0$ for
$i\neq0$ whose thick subcategory is $\Kb{\proj A}$. Its \emph{width} is
the difference between the highest and lowest degrees of its nonzero
terms.

By Rickard's theorem \cite{Ric}, a triangle
equivalence $\Phi:\Db A\to\Db B$ restricts to an equivalence
$\Kb{\proj A}\to\Kb{\proj B}$. If $\Psi$ is a quasi-inverse of $\Phi$ and
$\cpx T=\Psi(B_B)$, then $\cpx T$ is a tilting complex over $A$ and
\[
  \Phi X\simeq\mathbf{R}\Hom_A(\cpx T,X),\qquad
  H^i(\Phi X)\simeq\Hom_{\Db A}(\cpx T,X[i])
\]
for $X\in\Db A$ and every integer $i$.

We shall also use minimal complexes. A bounded complex of finitely generated
projective right $A$-modules is \emph{minimal} if its differentials have
image in the radical. A quasi-isomorphism between minimal complexes is an
isomorphism, because it induces an isomorphism modulo the radical in each
degree.

A triangle functor $\Phi:\Db A\to\Db B$ is \emph{nonnegative} if
$H^i(\Phi X)=0$ for $i<0$ and $X\in\Mod A$, and if $\Phi P$ is
represented by a bounded complex of projective right $B$-modules in
nonnegative degrees for each projective right $A$-module $P$
(see \cite[Definition~4.1]{HP}).

\topic{Singular equivalences of Morita type with level} The following will be used in Section~\ref{sec:compare}.

Let $A$ and $B$ be finite-dimensional algebras over a field $K$. All
bimodules are $K$-central. Put $A^e=A\otimes_K A\opp$ and
$B^e=B\otimes_K B\opp$. We regard $A$-$A$-bimodules as left
$A^e$-modules, and similarly for $B$. We use Wang's definition
\cite[Definition~2.1]{W} in the form of \cite[Definition~4.4]{CLW}. An
$A$-$B$-bimodule $M$ and a $B$-$A$-bimodule $N$, finitely generated and
projective on each side, define a \emph{singular equivalence of Morita
type with level $\ell$} for an integer $\ell\geq0$ if
\[
 M\otimes_B N\simeqs\Omega_{A^e}^{\ell}A,\qquad
 N\otimes_A M\simeqs\Omega_{B^e}^{\ell}B
\]
in the stable categories of left $A^e$-modules and left $B^e$-modules,
respectively. The singularity category of $A$ is the Verdier quotient
$\Dsg A=\Db A/\Kb{\proj A}$. A singular equivalence of Morita
type between $A$ and $B$ induces an equivalence $\Dsg A\simeq\Dsg B$ of
triangulated categories.


\section{Degree raising of derived delooping levels}\label{sec:raise}

In this section we bound the level of a higher degree through that of a lower degree, and prove Theorem~\ref{main:raise}.

We shall use the following elementary properties repeatedly.
\begin{Lem}\label{lem:bsc}
For $X, Y\in\Mod A$ and $k\geq1$,

$(1)$ $\delta_k$ is invariant under stable isomorphisms. 

$(2)$ $\delta_k(X)\leq\delta_{k+1}(X)$.

$(3)$ $\delta_k(X\oplus Y)\leq\max\{\delta_k(X),\delta_k(Y)\}$.
\end{Lem}
\begin{proof}
(1) For $P\in\proj A$, adding $1_P$ to $D_0\to X$ gives a resolution
of $X\oplus P$. Conversely, in a resolution of $X\oplus P$, the
composite $D_0\to X\oplus P\to P$ splits. Its kernel is stably
isomorphic to $D_0$ and replaces it in a resolution of $X$.
Thus $\delta_k$ is invariant under stable isomorphisms.

(2) A resolution in degree $k+1$ of length $m$ with witnesses $L_i$ is a resolution in degree $k$ with witnesses $\Omega L_i$, since $\Omega^{m-i}D_i\summ\Omega^{m+k}(\Omega L_i)$. Hence $\delta_k(X)\leq\delta_{k+1}(X)$.

(3) By the convention after Definition~\ref{def:res}, $X$ and $Y$ have
resolutions $D_i$ and $D_i'$ of the common length
$m=\max\{\delta_k(X),\delta_k(Y)\}$, with witnesses $L_i$
and $L_i'$. Their direct sum is a resolution of $X\oplus Y$ of length $m$, since $\Omega^{m-i}(D_i\oplus D_i')\summ\Omega^{m+k}(L_i\oplus L_i')$. Hence $\delta_k(X\oplus Y)\le\max\{\delta_k(X),\delta_k(Y)\}$.
\end{proof}

For a short exact sequence $0\to U\to V\to W\to0$ in $\Mod A$ and
$t\geq0$, the horseshoe lemma gives a projective right $A$-module
$P$ and an exact sequence
\[
 0\lra\Omega^t U\lra\Omega^t V\oplus P\lra\Omega^t W\lra0 .
\]
The summand $P$ appears because $\Omega^t$ is defined only up to
projective summands. The horseshoe lemma gives an exact sequence whose
middle term is $\Omega^tV\oplus P$ rather than $\Omega^tV$.

The next estimates are from \cite[Lemma~3.9]{WWC}
(see also \cite[Lemmas~3.2 and~3.3]{GI} for $t=1$).

\begin{Lem}\label{lem:syz}
For $X\in\Mod A$, $k\geq1$ and $t\geq0$,
\[
  \delta_{k+t}(\Omega^t X)\leq\delta_k(X)
       \leq t+\delta_{k+t}(\Omega^t X).
\]
\end{Lem}
\begin{proof}
For $0\leq i<m$ let $0\to C_{i+1}\to D_i\to C_i\to0$ be the steps of a resolution of $X$ of length $m$ in degree $k$. Thus $C_0=X$ and $C_{i+1}=\ker(D_i\to C_i)$, so that $C_{m+1}=0$ and $C_m\simeq D_m$. The horseshoe lemma gives $0\to\Omega^tC_{i+1}\to\Omega^tD_i\oplus P_i\to\Omega^tC_i\to0$ with $P_i$ projective. Then
\[
 0\lra\Omega^tD_m\lra\cdots\lra\Omega^tD_0\lra\Omega^tX\lra0
\]
is exact and
\[
 \Omega^{m-i}(\Omega^tD_i)=\Omega^{m-i+t}D_i
 \summ\Omega^{m+k+t}L_i=\Omega^{(m-i)+(k+t)}L_i ,
\]
so it is a resolution of $\Omega^tX$ of length $m$ in degree $k+t$ (for $m=0$ this is the single summand condition). Hence $\delta_{k+t}(\Omega^tX)\leq\delta_k(X)$.

Conversely, append the first $t$ steps of a projective resolution of $X$ to a resolution of $\Omega^tX$ of length $m$ in degree $k+t$. The index $i$ becomes $i+t$, the exponents $m-i$ and $m+k+t$ are unchanged, and the added terms are projective. Hence $\delta_k(X)\leq t+\delta_{k+t}(\Omega^tX)$.
\end{proof}

The extension inequality of Guo and Igusa is \cite[Lemma~3.1]{GI}. See also
\cite[Proposition~3.6]{WWLC} and \cite[Theorem~3.4]{GLZ}.

\begin{Lem}\label{lem:ext}
If $0\to U\to V\to W\to0$ is exact in $\Mod A$, then
\[
                \delta_k(V)\leq\delta_k(U)+\delta_k(W)+1.
\]
\end{Lem}
\begin{proof}
Suppose $a=\delta_k(U)$ and $c=\delta_k(W)$ are finite. We argue by
induction on $a$ for all $k$ at once. 

Take the last map $D_0\to U$ in
a resolution of length $a$ in degree $k$, and write $K$ for its kernel.
Lift a projective cover $P\to W$ to $V$. Together with $D_0\to U\to V$
this gives an epimorphism $D_0\oplus P\to V$ with kernel $H$.
Projection onto $P$ gives an exact sequence
\[
                  0\lra K\lra H\lra\Omega W\lra0 .
\]
If $a=0$, then $K=0$ and $\delta_{k+1}(H)\leq c$ by
Lemma~\ref{lem:syz}. If $a>0$, the remaining terms give
$\delta_{k+1}(K)\leq a-1$. Induction in degree $k+1$ gives
$\delta_{k+1}(H)\leq(a-1)+\delta_{k+1}(\Omega W)+1\leq a+c$.
In either case, append $D_0\oplus P\to V$ to a resolution $0\to E_{a+c}\to\cdots\to E_0\to H\to0$ of $H$ of length $a+c$
in degree $k+1$, and set $m=a+c+1$. For $i\ge1$ the term $E_{i-1}$ becomes the term of index $i$ in the longer sequence. So its exponents $m-i=a+c+1-i$ and $m+k=a+c+1+k$ are those it already has in degree $k+1$. For the last term, the condition on $D_0$ gives $\Omega^aD_0\summ\Omega^{a+k}L_0$. Since $P$ is projective, this gives $\Omega^a(D_0\oplus P)\summ\Omega^{a+k}L_0$. Applying $\Omega^{c+1}$ to this gives $\Omega^m(D_0\oplus P)\summ\Omega^{m+k}L_0$, so $V$ has a resolution of length $m$ in degree $k$.
\end{proof}

The following bound is due to Wei, Wu and Cao \cite[Lemma~4.14]{WWC}.

\begin{Koro}\label{cor:loewy}
Let $h$ be the least positive integer with $(\rad A)^h=0$. For every $k\geq1$,
\[
         d_k(A)\leq g_k(A)\leq h\bigl(d_k(A)+1\bigr)-1 .
\]
\end{Koro}
\begin{proof}
The inequality $d_k(A)\le g_k(A)$ holds because $d_k(A)$ is the supremum over simple modules. The radical filtration of $X\in\Mod A$
has at most $h$ nonzero factors. Each is a direct sum of simple modules,
so by Definition~\ref{def:res}(3) and Lemma~\ref{lem:bsc}(3) its
$k$-derived delooping level is at most $d_k(A)$. The $h$ factors give $h-1$
extensions, and applying Lemma~\ref{lem:ext} successively to them gives
$g_k(A)\le h(d_k(A)+1)-1$.
\end{proof}

The next estimate passes from $X\oplus Y$ to $X$ at the cost of one degree,
provided that $\Omega Y$ is a summand in $\St A$ of an $r$-th
syzygy. It is used in Proposition~\ref{prop:raising} to remove the
complements added during the induction. The argument follows the proof of
\cite[Proposition~3.6]{WWLC}.

\begin{Lem}\label{lem:remove}
Let $X,Y\in\Mod A$ and let $r\geq1$. If
$\Omega Y\summ\Omega^r L$ for some $L\in\Mod A$, then
\[
                    \delta_r(X)\leq\delta_r(X\oplus Y)+1.
\]
\end{Lem}
\begin{proof}
For a projective cover $p:P_Y\to Y$, the sequence
\[
 0\lra\Omega Y\lra X\oplus P_Y
       \xrightarrow{\,1_X\oplus p\,}X\oplus Y\lra0
\]
is exact. The hypothesis says that $\delta_r(\Omega Y)=0$.
The result follows by applying Lemma~\ref{lem:ext} and removing the projective summand $P_Y$ by Lemma~\ref{lem:bsc}(1).
\end{proof}

The following proposition is the key step of the section.
\begin{Prop}\label{prop:raising}
Suppose that $X\in\Mod A$ has a resolution of length $m$ in degree $k$
with terms $D_i$ and witnesses $L_i$ as in Definition~\ref{def:res}. Then
\[
       \delta_{k+1}(X)\leq m+\sum_{i=0}^m\bigl(\delta_1(L_i)+1\bigr).
\]
\end{Prop}

\begin{proof}
Let $C_0=X$ and $C_{i+1}=\ker(D_i\to C_i)$, so $C_m\simeq D_m$. Break the given resolution into short
exact sequences $0\to C_{i+1}\to D_i\to C_i\to0$ for $0\leq i<m$. Set
\[
        M_i=\Omega^{m-i}D_i,\qquad E_i=\Omega^{m-i}C_i
                         \qquad(0\leq i\leq m).
\]
Thus $E_0=\Omega^m X$ and $E_m=M_m$. For each $i<m$ there is an
exact sequence
\[
            0\lra M_i\lra E_i\oplus P_i\lra E_{i+1}\lra0
\]
with $P_i$ projective. Indeed, take a projective cover $P\to D_i$
and let $K$ be the kernel of $P\to D_i\to C_i$. Since $P\to C_i$ is
surjective, $K\simeq\Omega C_i\oplus P'$ with $P'$ projective.
Taking $m-i-1$ syzygies of $0\to\Omega D_i\to K\to C_{i+1}\to0$
gives the required sequence, with $P_i$ the projective summand coming from
the syzygies. For $i=m-1$ no syzygy is taken and $P_i=P'$.

By the summand condition, choose $N_i$ and a projective right $A$-module
$Q_i$ such that
\[
                   M_i\oplus N_i\simeq\Omega^{m+k}L_i\oplus Q_i .
\]
To keep track of the complements, put
$Z_i=E_i\oplus\bigoplus_{j=i}^mN_j$.
Add the split exact sequence $0\to N_i\to N_i\oplus\bigoplus_{j=i+1}^mN_j\to\bigoplus_{j=i+1}^mN_j\to0$
to the sequence for $E_i$. This gives
\[
        0\lra M_i\oplus N_i\lra Z_i\oplus P_i\lra Z_{i+1}\lra0 .
\]
Set $r=m+k+1$. By stable invariance and Lemma~\ref{lem:syz},
$\delta_r(M_i\oplus N_i)=\delta_r(\Omega^{m+k}L_i)\leq\delta_1(L_i)$.
Starting with $Z_m=M_m\oplus N_m$ and applying Lemma~\ref{lem:ext}
successively, we obtain
\[
             \delta_r(Z_0)+1\leq
                   \sum_{i=0}^m\bigl(\delta_1(L_i)+1\bigr).
\]

Finally, setting $N=\bigoplus_{i=0}^mN_i$, we have $Z_0=E_0\oplus\bigoplus_{j=0}^mN_j=\Omega^m X\oplus N$.
Since $N\summ\Omega^{m+k}(\bigoplus_{i=0}^mL_i)$, we have
$\Omega N\summ\Omega^r(\bigoplus_{i=0}^mL_i)$. By Lemmas~\ref{lem:syz} and~\ref{lem:remove} we obtain
\[
     \delta_{k+1}(X)\leq m+\delta_r(\Omega^m X)
                      \leq m+\delta_r(Z_0)+1 .
\]
\end{proof}


\begin{Rem}    
The device of Proposition~\ref{prop:raising} appears in \cite[Proposition~3.4 and Lemma~6.6]{ChGap}, where derived and sub-derived delooping levels are compared in a single degree.
\end{Rem}

We are now ready to prove Theorem~\ref{main:raise}.

\begin{proof}[Proof of Theorem~\ref{main:raise}]
Suppose that $\ddell(A)<\infty$. By Corollary~\ref{cor:loewy},
$b=g_1(A)$ is finite, since $b\le h(d_1(A)+1)-1$ and $d_1(A)=\ddell(A)$. If $m=\delta_k(X)<\infty$, then
Proposition~\ref{prop:raising} gives, since $\delta_1(L_i)\le b$ for each of the $m+1$ witnesses,
\[
 \delta_{k+1}(X)+1\leq m+(m+1)(b+1)+1=(b+2)(\delta_k(X)+1).
\]
The inequality also holds if $\delta_k(X)=\infty$. Taking the supremum
over $X$ gives $g_{k+1}(A)+1\leq (b+2)(g_k(A)+1)$. Starting with $g_1(A)=b$
we obtain $g_k(A)+1\leq (b+1)(b+2)^{k-1}$ by induction.
For the equivalences, $d_1(A)\le d_k(A)\le g_k(A)$ gives (1) implies (2)
and (3) implies (2). If (2) holds, then $d_1(A)<\infty$, and the bound
proved above gives $g_k(A)<\infty$ for every $k$, which is (3).
\end{proof}

\section{Failure of a uniform bound}\label{sec:failure}

In this section we prove that there are algebras $A$ such that $\sup_{k\ge1}g_k(A)=\infty$ while each $g_k(A)<\infty$.

\begin{Theo}\label{theo:general}
Let $K$ be a field, $\Lambda$ a finite-dimensional $K$-algebra, and $Z$ a nonprojective indecomposable Gorenstein projective left $\Lambda$-module such that, in the stable category $\T=\underline{\Gproj}\,\Lambda$,
\[
 \T(Z,Z[i])\simeq
 \begin{cases}
   K,&i=-1,0,\\
   0,&i\notin\{-1,0\}.
 \end{cases}
\]
Set $C=\End_\Lambda(\Lambda\oplus Z)\opp$ and $D=\Hom_K(-,K)$,
\[
 R=K[\varepsilon]/(\varepsilon^2),\qquad I=D({}_CC),\qquad
 A=\begin{pmatrix}R&I\\0&C\end{pmatrix},
\]
where the left $R$-action on $I$ factors through $R\twoheadrightarrow K$ so that $\varepsilon I=0$, and the right $C$-action is induced by duality on the regular left $C$-module. Let $h$ be the Loewy length of $A$. Then $\dell(A)=\ddell(A)=0$ and
\[
 \left\lfloor k/2\right\rfloor
 \le d_k(A)\le g_k(A)\le h^k-1
 \qquad(k\ge1).
\]
In particular, $\sup_{k\ge1}g_k(A)=\infty$.
\end{Theo}

Notation. Here $e$ is the lower diagonal idempotent of $A$, $f=1-e$, and
$E=fA/\rad(fA)$. A right $A$-module is \emph{old} if it is annihilated by
$e$. It is then a right $C$-module through $A\to C$. Put
$V=\Lambda\oplus Z$ and $F=\Hom_\Lambda(V,-)$. Let
$S=D(\operatorname{top}FZ)$, an old right $A$-module, and let
$H^i(X)=\T(X,Z[i])$ for $X\in\Gproj\Lambda$.


\begin{proof}[Proof of Theorem~\ref{theo:general}]
\emph{Upper bound.} Since $\varepsilon I=0$,
\[
 fA=R\oplus I,\qquad \rad(fA)=E\oplus I,\qquad E\simeq K .
\]
Since $A$ is triangular and $R$ is local, a simple right $A$-module either
has $Tf\ne0$, in which case $Tf$ is a simple right $R$-module and
$T\simeq E$, or has $Tf=0$, in which case $T=Te$ and $T\in\Mod C$. In the
second case $T\hookrightarrow I$. Indeed, $I=D({}_CC)$ is an injective
cogenerator of $\Mod C$, so there is a nonzero map $T\to I$, and this map
is injective because $T$ is simple. Hence $T\subseteq\rad(fA)$, so
$fA\to fA/T$ is a projective cover and
\[
 T\simeq\Omega_A(fA/T),\qquad \delta_1^A(T)=\delta_1^A\bigl(\Omega_A(fA/T)\bigr)=0
\]
by Definition~\ref{def:res} with $m=0$, $L_0=fA/T$. In the first case
$T\simeq E\subseteq\rad(fA)$ as well. Then $fA\to fA/E$ is a projective
cover with kernel $E$, and $E\simeq\Omega_A(fA/E)$, so
$\delta_1^A(E)=0$ by the same definition. Therefore
\[
 d_1(A)=\sup_{T\ \mathrm{simple}}\delta_1^A(T)=0,\qquad \dell(A)=\ddell(A)=0 .
\]
Lemma~\ref{lem:syz}, applied to $X=fA/T$ and $t=1$, gives $\delta_{k+1}^A(T)\le\delta_k^A(fA/T)$, hence
\[
 d_{k+1}(A)\le g_k(A)\qquad(k\ge1).
\]
Corollary~\ref{cor:loewy} reads $g_k(A)+1\le h(d_k(A)+1)$, so
\[
 g_k(A)+1\le h\bigl(g_{k-1}(A)+1\bigr)\ (k\ge2),\qquad g_1(A)+1\le h=h(d_1(A)+1),
\]
and induction on $k$, with $d_1(A)=0$ and $d_k(A)\le g_{k-1}(A)$ for $k\ge2$, yields
\[
 d_k(A)+1\le h^{k-1},\qquad g_k(A)+1\le h^{k}\qquad(k\ge1).
\]
Thus $g_k(A)\le h^k-1$ for $k\ge1$.

\emph{Lower bound.} Since $\delta_k^A(S)$ is nondecreasing in $k$, an estimate in degree $2r$ gives one in every degree $k$ with $2r\le k$. Hence $\delta_{2r}^A(S)\ge r$ yields $d_k(A)\ge\lfloor k/2\rfloor$. So we prove $\delta_{2r}^A(S)\ge r$ for every $r\ge1$. Suppose $\delta_{2r}^A(S)\le r-1$. Lemma~\ref{tower} gives $X_0=Z$ and $a_b\colon X_b\to X_{b+1}$ in $\Gproj\Lambda$. Applying $F$ gives $M_b=FX_b$, $u_b=Fa_b$ and the chain
\[
 M_r\xrightarrow{u_r}M_{r+1}\longrightarrow\cdots
 \xrightarrow{u_{2r-1}}M_{2r}.
\]
Proposition~\ref{maps}(1) and~(2) supply the hypotheses of
Proposition~\ref{obstruction} for $m=r-1$, $k=t=2r$ (note that $t>m$) and
the chain $B_0=M_r,\dots,B_r=M_{2r}$, which has $m+1=r$ maps $u_r,\dots,u_{2r-1}$. Its sources are $M_r,\dots,M_{2r-1}$, and $\pd_CM_b=2b\le2(2r-1)<2r+2r-1$ for $r\le b\le2r-1$. Thus Proposition~\ref{obstruction} gives $\Tor_{2r}^C(S,u_{2r-1}\circ\cdots\circ u_r)=0$. On the other hand Proposition~\ref{maps}(3) makes this composite an isomorphism $\Tor_{2r}^C(S,M_r)\to\Tor_{2r}^C(S,M_{2r})$ and gives $\Tor_{2r}^C(S,M_r)\ne0$. So the composite is nonzero. This contradicts $\delta_{2r}^A(S)\le r-1$, so $\delta_{2r}^A(S)\ge r$, and then
\[
 d_k(A)\ge\delta_k^A(S)\ge r\qquad(2r\le k),
\]
so $d_k(A)\ge\lfloor k/2\rfloor$. This and the upper bound give the displayed inequality and $\sup_kg_k(A)=\infty$.
\end{proof}

The hypothesis of Proposition~\ref{obstruction} concerns left $C$-modules,
whereas a resolution of $S$ in degree $k$ lies over $A$. The next lemma
passes between the two. It describes $(\Omega_A^nY)e$, for $Y\in\Mod A$,
in terms of syzygies over $C$.

\begin{Lem}\label{syzygy}
For $Y\in\Mod A$ and $n\ge1$, put $U=\Omega_C(Ye)$. Then
\[
 (\Omega_A^nY)e\ \in\
 \add\left(C\ \oplus\ \Omega_C^{n-1}U\ \oplus\
          \bigoplus_{j=0}^{n-1}\Omega_C^j I\right).
\]
\end{Lem}
\begin{proof}
For a projective right $A$-module $P$,
\[
 P\in\add(fA\oplus eA),\qquad fA=R\oplus I,\qquad eA=C,\qquad (fA)e=I,\qquad (eA)e=C,
\]
hence $Pe\in\add(C\oplus I)$. For a projective cover $P\to Z$ and $Z_e=Ze$, exactness of $(-)e$ gives $0\to(\Omega_AZ)e\to Pe\to Z_e\to0$. With a projective cover $Q\to Z_e$ over $C$, Schanuel's lemma gives
\[
 (\Omega_AZ)e\ \in\ \add\bigl(C\oplus\Omega_CZ_e\oplus I\bigr).
\]
Iterate the displayed membership. Suppose $(\Omega_A^iY)e\in\add\bigl(C\oplus\Omega_C^i(Ye)\oplus\bigoplus_{j=0}^{i-1}\Omega_C^jI\bigr)$, and let $P_i\to\Omega_A^iY$ be a projective cover. Exactness of $(-)e$ and Schanuel's lemma give $(\Omega_A^{i+1}Y)e\in\add\bigl(P_ie\oplus\Omega_C((\Omega_A^iY)e)\bigr)$. Since $P_ie\in\add(C\oplus I)$ and $\Omega_CC$ is projective, applying $\Omega_C$ to the decomposition at level $i$ puts $\Omega_C((\Omega_A^iY)e)$ in the same form with $i$ replaced by $i+1$. At $i=n$ this is the displayed membership with $U=\Omega_C(Ye)$.
\end{proof}

The next proposition is the form in which the lower bound of
Theorem~\ref{theo:general} uses a bound on $\delta_k^A(S)$. A short
resolution of $S$ in degree $k$ forces a $\Tor$-group over $C$ to vanish
along any chain of $m+1$ maps. The sources of the chain have projective
dimension below $t+k-1$, and the maps vanish on $\Ext^i(-,C)$ for $i>0$.

\begin{Prop}\label{obstruction}
Let $m\ge0$ and let $S$ be an old right $A$-module. Suppose $\delta_k^A(S)\le m$. Fix $t>m$ and a sequence of finitely generated left $C$-modules
\[
 B_0\xrightarrow{u_1}B_1\longrightarrow\cdots
       \xrightarrow{u_{m+1}}B_{m+1}.
\]
If $\pd_C B_{j-1}<t+k-1$ and $\Ext_C^i(u_j,C)=0$ for all $i>0$ and all $1\le j\le m+1$, then
\[
 \Tor_t^C(S,u_{m+1}\circ\cdots\circ u_1)=0.
\]
\end{Prop}
\begin{proof}
Set $n=m+k$ and $s=t-m>0$. By $\delta_k^A(S)\le m$ and Definition~\ref{def:res} there are short exact sequences
$0\to Y_{i+1}\to D_i\to Y_i\to0$, $0\le i<m$, with $Y_0=S$ and $Y_{i+1}=\ker(D_i\to Y_i)$, and witnesses $L_i$ satisfying $\Omega_A^{m-i}D_i\summ\Omega_A^{m+k}L_i$. Put
\[
 W_i=\Omega_A^{m-i}D_i,\qquad L'_i=\Omega_A^{m-i}Y_i .
\]
Thus $W_i\summ\Omega_A^nL_i$, because $n=m+k$ and
$\Omega_A^{m-i}D_i\summ\Omega_A^{m+k}L_i$ is exactly the condition on the
witness $L_i$. Here $\summ$ denotes a direct summand in $\St A$, as in
Section~\ref{sec:pre}. Apply Lemma~\ref{syzygy} to $Y=L_i$ and put
$U=\Omega_C(L_ie)$. This gives
\[
 (\Omega_A^nL_i)e\ \in\ \add\Bigl(C\ \oplus\ \Omega_C^{n-1}U\ \oplus\ \bigoplus_{\ell=0}^{n-1}\Omega_C^\ell I\Bigr).
\]
We next compute $\Tor_s^C(-,u_j)$ on the three types of summands $C$, $\Omega_C^{n-1}U$ and $\Omega_C^\ell I$ with $0\le\ell\le n-1$. Since $C$ is projective,
\[
 \Tor_s^C(C,B_{j-1})=0 .
\]
The dimension shift $\Tor_q^C(\Omega_C^jV,N)\simeq\Tor_{q+j}^C(V,N)$, valid for every left $C$-module $N$, $j\ge0$ and $q\ge1$, gives
\[
 \Tor_s^C(\Omega_C^{n-1}U,B_{j-1})\simeq\Tor_{s+n-1}^C(U,B_{j-1})=0,
\]
the vanishing because $s+n-1=t+k-1>\pd_CB_{j-1}$. Also $\Tor_q^C(D({}_CC),N)\simeq D\Ext_C^q(N,{}_CC)$ for every left $C$-module $N$ and $q\ge0$, whence
\[
 \Tor_s^C(\Omega_C^\ell I,u_j)\simeq\Tor_{s+\ell}^C(I,u_j)\simeq D\Ext_C^{s+\ell}(u_j,{}_CC)=0,
\]
the vanishing because $I=D({}_CC)$, $0\le\ell\le n-1$, $s+\ell\ge s\ge1$ and $\Ext_C^i(u_j,C)=0$ for $i>0$. In particular $\Tor_s^C(-,u_j)$ vanishes on $\add(C\oplus I)$, so $\Tor_s^C((\Omega_A^nL_i)e,u_j)=0$. Since $W_ie$ differs from $(\Omega_A^nL_i)e$ by a summand in $\add(C\oplus I)$, we get $\Tor_s^C(W_ie,u_j)=0$ for all $i$ and $j$. The horseshoe lemma applied to the sequences $0\to Y_{i+1}\to D_i\to Y_i\to0$ gives short exact sequences
\[
 0\longrightarrow W_i\longrightarrow L'_i\oplus P_i
 \longrightarrow L'_{i+1}\longrightarrow0\qquad(0\le i\le m)
\]
with $P_i$ projective over $A$. Since $Y_m\simeq D_m$, we have $W_m=L'_m$, so $\Tor_s^C(L'_me,u_j)=0$. For $s>0$ the summands $P_ie$ lie in $\add(C\oplus I)$, on which $\Tor_s^C(-,u_j)$ vanishes. So the long exact $\Tor$ sequence of $0\to W_ie\to L'_ie\oplus P_ie\to L'_{i+1}e\to0$ gives an injection $\Tor_s^C(L'_ie,u_j)\to\Tor_s^C(L'_{i+1}e,u_j)$. Descending induction on $i$ therefore gives $\Tor_s^C(L'_ie,u_j)=0$ for all $i$. Since $S$ is old, $Se=S$. Iterating the argument of Lemma~\ref{syzygy} $m$ times (for $m=0$ nothing is to be shown) gives $L'_0e\oplus Q\simeq\Omega_C^mS\oplus N_1$, with $Q$ projective and $N_1\in\add(C\oplus I)$. On $Q$ the functor $\Tor_s^C(-,u_j)$ vanishes because $Q$ is projective, and on $N_1$ it vanishes by the same argument as above. With $\Omega_C^mS=\Omega_C^m(Se)$ the dimension shift gives
\[
 \Tor_s^C(L'_0e,u_j)\simeq\Tor_{s+m}^C(S,u_j)=\Tor_t^C(S,u_j),
\]
so $\Tor_t^C(S,u_j)=0$ for all $j$, and composing over $j$ gives $\Tor_t^C(S,u_{m+1}\circ\cdots\circ u_1)=0$.
\end{proof}

By the hypothesis on $Z$, $H^i(Z)$ is one-dimensional for $i=-1,0$ and zero otherwise.
Lemma~\ref{tower} is proved from short exact sequences in $\Gproj\Lambda$
rather than from shifts in $\T$. The next lemma provides them, one
suspension of $Z$ at a time.

\begin{Lem}\label{shifts}
Set $U_0=Z$. There exist short exact sequences in $\Gproj\Lambda$
\[
 0\longrightarrow U_j\longrightarrow Q_j\longrightarrow U_{j+1}
 \longrightarrow0,\qquad j\ge0,
\]
with each $Q_j$ projective, such that $U_j\simeq Z[j]$ in $\T$. Hence
\[
 H^i(U_j)=\T(Z[j],Z[i])\simeq\T(Z,Z[i-j])
\]
is one-dimensional exactly for $i=j-1,j$.
\end{Lem}
\begin{proof}
Take $U_j$ to be successive cosyzygies from a complete projective
resolution of $Z$. Let that resolution be
$\cdots\to P^{-1}\to P^0\to P^1\to\cdots$, with
$Z=\ker(P^0\to P^1)$ and all cycles Gorenstein projective. Then
$U_j=\ker(P^j\to P^{j+1})$ and $Q_j=P^j$ is projective. In $\T$,
cosyzygies implement the suspension $[1]$, so $U_j\simeq Z[j]$. Hence
$H^i(U_j)\simeq\T(Z,Z[i-j])$, which by the hypothesis on $Z$ is
one-dimensional exactly for $i-j\in\{-1,0\}$.
\end{proof}

Each step of the tower below extends $X_b$ by one more suspension of $Z$,
so that $H^i(X_b)$ is one-dimensional for $i=-1,2b$ and zero otherwise. The
successive quotients are the modules $U_{2b+2}$ of Lemma~\ref{shifts}.

\begin{Lem}\label{tower}
There exist $X_0=Z$ and short exact sequences of Gorenstein projective modules
\[
 0\longrightarrow X_b\xrightarrow{a_b}X_{b+1}
 \longrightarrow U_{2b+2}\longrightarrow0,\qquad b\ge0,
\]
such that $H^i(X_b)$ is one-dimensional for $i=-1,2b$ and zero otherwise.
\end{Lem}
\begin{proof}
The base case $b=0$ is the given cohomology of $Z$. We induct on $b$, maintaining that $X_b$ has a filtration with factors $U_{2j}$, $0\le j\le b$. By Lemma~\ref{shifts}, $U_j\simeq Z[j]$ in $\T$ and $H^i(Z)$ vanishes outside $i=-1,0$. Hence
\[
 \T(U_{2b+2},U_{2j}[1])=\T(Z,Z[2j-2b-1])=0\qquad(0\le j\le b-1),
\]
because $2j-2b-1\le-3<-1$. For $b\ge1$ the induction hypothesis
refines the filtration of $X_b$ to $0\to X_{b-1}\to X_b\to U_{2b}\to0$, where
$X_{b-1}$ is the term of the tower at $b-1$, filtered by $U_{2j}$ with
$0\le j\le b-1$. The long exact sequence
\[
 \cdots\to\T(U_{2b+2},X_{b-1}[1])\to\T(U_{2b+2},X_b[1])
 \to\T(U_{2b+2},U_{2b}[1])\to\T(U_{2b+2},X_{b-1}[2])\to\cdots
\]
has vanishing first and fourth terms. The functor $\T(U_{2b+2},-)$ carries
a filtration to long exact sequences. On the factors $U_{2j}$ with
$0\le j\le b-1$ its value on the shifts $[i]$ is
$\T(Z,Z[2j-2b-2+i])=0$ for $i=1,2$, by the count above. For $b=0$ the module
$X_{-1}$ is absent and the sequence is the one of the identity
$X_0=U_0=Z$. Hence the middle map is an isomorphism, and
\[
 \T(U_{2b+2},X_b[1])\xrightarrow{\ \sim\ }
 \T(U_{2b+2},U_{2b}[1])\simeq\T(Z,Z[-1])\simeq K.
\]
Choose a nonzero element $\theta_b$ of $\T(U_{2b+2},X_b[1])$. It corresponds to an extension
$0\to X_b\to X_{b+1}\to U_{2b+2}\to0$. Since $\Gproj\Lambda$ is extension-closed, $X_{b+1}$ is Gorenstein projective.

A short exact sequence in $\Gproj\Lambda$ is a triangle in $\T$, and
$H^i(-)=\T(-,Z[i])$ is contravariant, so the long exact sequence reads
\[
 \cdots\to H^i(U_{2b+2})\to H^i(X_{b+1})\to H^i(X_b)
 \xrightarrow{\ \partial\ }H^{i+1}(U_{2b+2})\to\cdots .
\]
By the induction hypothesis and Lemma~\ref{shifts}, $H^i(X_b)$ is supported at $i=-1,2b$
and $H^i(U_{2b+2})$ at $i=2b+1,2b+2$. Hence
\[
 H^{-1}(X_{b+1})\simeq H^{-1}(X_b)\simeq K,\qquad
 H^{2b}(X_{b+1})=\ker\partial=0 ,
\]
the second because $\partial$ sends a class $g$ to $g[1]\circ\theta_b$, and
both its source and its target are one-dimensional. Every other
slot but $2b+1$ and $2b+2$ vanishes, because in those slots the two
neighbouring groups of the sequence are zero. At $2b+1$ the sequence gives $H^{2b+1}(U_{2b+2})\to H^{2b+1}(X_{b+1})\to 0$,
and at $2b+2$ it gives $H^{2b+2}(U_{2b+2})\to H^{2b+2}(X_{b+1})\to 0$, so both
dimensions are at most $1$. For a triangle the alternating sum
$\chi(X)=\sum_i(-1)^i\dim_KH^i(X)$ is additive, which follows from the
corresponding sums in a long exact sequence. Each of $X_b$ and $U_{2b+2}$ has one one-dimensional group in an odd degree
and one in an even degree, so $\chi(X_b)=\chi(U_{2b+2})=0$, and we get
$\chi(X_{b+1})=0$. With all slots but $-1,2b+1,2b+2$ zero, this reads
\[
 0=\chi(X_{b+1})=-1-\dim H^{2b+1}(X_{b+1})+\dim H^{2b+2}(X_{b+1}),
\]
so $H^{2b+1}(X_{b+1})=0$ and $H^{2b+2}(X_{b+1})\simeq K$.
\end{proof}

The hypotheses of Proposition~\ref{obstruction} on the chain $M_b=FX_b$
require two properties. The first is the vanishing and nonvanishing of the
$\Tor$-groups over $C$. The second is the projective dimensions of the
terms. The next lemma gives the first. The proposition after it gives the
second, together with the induced maps on $\Tor$.

\begin{Lem}\label{S-tensor}
$S\otimes_C FZ\ne0$, and $S\otimes_C FQ=0$ for every projective $\Lambda$-module $Q$.
\end{Lem}
\begin{proof}
Since $Z$ is a summand of $V$ and $F=\Hom_\Lambda(V,-)$ is an equivalence
from $\add V$ onto $\proj C$, the module $FZ$ is an indecomposable
projective right $C$-module, and $\operatorname{top}FZ$ is simple. For a
finite-dimensional left $C$-module $P$ we have
$S\otimes_C P\simeq D\Hom_C(P,\operatorname{top}FZ)$. Since
$\operatorname{top}FZ\ne0$, this gives $S\otimes_CFZ\ne0$. For a
projective $\Lambda$-module $Q$, the module $FQ$ is projective over $C$ and
has no summand $FZ$, because $Z$ is nonprojective. Hence
$\Hom_C(FQ,\operatorname{top}FZ)=0$ and $S\otimes_CFQ=0$.
\end{proof}

\begin{Prop}\label{maps}
The modules $M_b=FX_b$ and the maps $u_b=Fa_b$ satisfy the following.
\begin{enumerate}
 \item $\pd_C M_b=2b$ for $b\ge0$.
 \item $\Ext_C^i(u_b,C)=0$ for all $b\ge0$ and $i>0$.
 \item For $r\ge1$, $\Tor_{2r}^C(S,M_r)\ne0$, and $\Tor_{2r}^C(S,u_b)$ is an isomorphism whenever $b\ge r$.
\end{enumerate}
\end{Prop}
\begin{proof}
We prove (1) in two steps. The bound $\pd_CM_b\le2b$ is obtained from the
sequences $0\to U_j\to Q_j\to U_{j+1}\to0$ and
$0\to X_b\to X_{b+1}\to U_{2b+2}\to0$. The reverse inequality comes from the
comparison at the end of this paragraph. To apply $F=\Hom_\Lambda(V,-)$ to
those sequences we need it to be exact on them. This functor preserves the
exactness of a short exact sequence whose left-hand term $L$ satisfies
$\Ext_\Lambda^1(V,L)=0$. The left-hand terms occurring here are the $U_j$
and the $X_b$, and both vanish under $\Ext_\Lambda^1(V,-)$, as we check
next. First, $U_j$ is the $j$-th cosyzygy of $Z$ in a complete projective
resolution (Lemma~\ref{shifts}). So the sequences
$0\to U_k\to Q_k\to U_{k+1}\to0$ with $Q_k$ projective give, one degree at a
time, $\Ext_\Lambda^1(V,U_j)\simeq\Ext_\Lambda^{1+j}(V,Z)$, and
$\Ext_\Lambda^{1+j}(V,Z)=\T(V,Z[1+j])=0$ for $j\ge0$. Here we use that
$\Lambda$ is projective and that $\T(Z,Z[i])$ vanishes for
$i\notin\{-1,0\}$. Second, the filtration of $X_b$ by $U_{2j}$,
$0\le j\le b$, gives $\Ext_\Lambda^1(V,X_b)=0$ as well. Hence $F$ preserves
exactness of the sequences defining $U_{j+1}$ and $X_{b+1}$. Splicing, for
$j>0$,
\[
 0\to FZ\to FQ_0\to\cdots\to FQ_{j-1}\to FU_j\to0,
\]
so $\pd_C FU_j\le j$. A filtration of $X_b$ with factors $U_{2j}$, $0\le j\le b$, gives one of $M_b$ with factors $FU_{2j}$, hence
\[
 \pd_C M_b\le\max_{0\le j\le b}\pd_C FU_{2j}=2b .
\]
For the reverse inequality we use the following comparison, valid for
$X\in\Gproj\Lambda$ and $i>0$,
\[
 \Ext_C^i(FX,C)\simeq\Ext_\Lambda^i(X,V).
\]
Indeed, a finite projective resolution of $FX$ lifts to a complex
$T_\bullet\to X$ with $T_j\in\add V$. Such a lift exists because
$\Hom_C(FT,FY)\simeq\Hom_\Lambda(T,Y)$ for $T\in\add V$ and any $Y$. This
complex is exact. Indeed, applying $F$ returns the chosen resolution, and
$\Hom_\Lambda(\Lambda,-)$ is a summand of $F$. Moreover
$\Ext_\Lambda^{>0}(V,V)=0$, by the hypothesis on $\T(Z,Z[i])$ and the
projectivity of $\Lambda$. Hence every $T_j$ is acyclic for
$\Hom_\Lambda(-,V)$. Thus $\Ext_\Lambda^i(X,V)$ is computed by applying
$\Hom_\Lambda(-,V)$ to $T_\bullet$, and the resulting complex is
$\Hom_C(FT_\bullet,FV)$ with $FV=C$. Consequently
\[
 \Ext_C^i(M_b,C)\simeq\Ext_\Lambda^i(X_b,V)\simeq\T(X_b,Z[i])
 =\begin{cases}K,& i=2b,\ b>0,\\ 0,&\text{otherwise},\end{cases}
\]
the last step using $V=\Lambda\oplus Z$ with $\Lambda$ projective, together with Lemma~\ref{tower}. For $b=0$ this display reads $\Ext_C^i(M_0,C)=0$ for all $i>0$, hence $\pd_CM_0=0$. For $b\ge1$ it gives $\pd_CM_b\ge2b$, and with the bound obtained above this proves (1). For (2) we have to show that the induced map
\[
 \Ext_C^i(u_b,C)\colon\Ext_C^i(M_{b+1},C)\to\Ext_C^i(M_b,C)
\]
is zero for every $i>0$. Its source is supported at $i=2b+2$ and its target at $i=2b$, so in each
degree $i>0$ at least one of them is zero, and so is the map.

For (3), the intermediate syzygies of the displayed resolution of $FU_j$ are $FU_{j-1},\dots,FU_0=FZ$. Hence dimension shifting gives $\Tor_i^C(S,FU_j)\simeq\Tor_0^C(S,FU_{j-i})=S\otimes_CFU_{j-i}$ for $0\le i\le j$. Moreover $\Tor_i^C(S,FU_j)\simeq\Tor_{i-j}^C(S,FZ)=0$ for $i>j$, since $FZ$ is projective. Since $S\otimes_CFQ_{k-1}=0$ for the projective $Q_{k-1}$, tensoring $0\to FU_{k-1}\to FQ_{k-1}\to FU_k\to0$ with $S$ gives $S\otimes_CFU_k=0$ for $k\ge1$, while $S\otimes_CFZ\ne0$ by Lemma~\ref{S-tensor}. Thus $\Tor_i^C(S,FU_j)\ne0\iff i=j$. The tower sequence at $b=r-1$, together with $\pd_CM_{r-1}=2r-2<2r$, makes
the two neighbouring groups in the long exact $\Tor$ sequence vanish, so
\[
 \Tor_{2r}^C(S,M_r)\simeq\Tor_{2r}^C(S,FU_{2r}),
\]
and the group on the right is nonzero, since $\Tor_i^C(S,FU_j)\ne0$ exactly
for $i=j=2r$. For $b\ge r$ we have $2r<2b+2$ and $2r+1<2b+2$, hence
$\Tor_{2r}^C(S,FU_{2b+2})=0=\Tor_{2r+1}^C(S,FU_{2b+2})$, and the long exact
$\Tor$ sequence of $0\to M_b\to M_{b+1}\to FU_{2b+2}\to0$ gives
$\Tor_{2r}^C(S,M_b)\simeq\Tor_{2r}^C(S,M_{b+1})$.
\end{proof}



We now present a concrete example satisfying the hypotheses of Theorem~\ref{theo:general}.

\begin{Exm}
Following \cite[Section~3.2]{HC}, fix $q\in K^\times$ of infinite
multiplicative order and set $H=K\langle x,y\rangle/(x^2,y^2,xy+qyx)$ and
$M_0=H/H(x+y)$. This seed yields the algebra
$C_H=\End_H(H\oplus M_0)\opp$. Let $e,f\in C_H$ be the idempotents belonging
to the summands $H$ and $M_0$. Then $K_\eta=C_H/C_HeC_H$ is a one-dimensional
simple left $C_H$-module, where $\eta\colon C_H\twoheadrightarrow
C_H/C_HeC_H\simeq K$ is the corresponding character. Set
\[
 E_0=(C_H\otimes_KC_H)\ltimes D(C_H\otimes_KC_H),\qquad
 \mathsf X=K_\eta\otimes_KK_\eta ,
\]
so that $\mathsf X$ is a one-dimensional simple $E_0$-module.
Put $p=f\otimes f$, so that $(\eta\otimes\eta)(p)=1$. Then
$1\mapsto(0,\eta\otimes\eta)$ defines an $E_0$-linear map
$j\colon\mathsf X\to E_0p$, which is injective because $\mathsf X$ is simple.
 By \cite[Section~6.1]{HC}, there is a
separately projective $E_0$-bimodule $F_0$ with stable isomorphisms
$\psi_1,\psi_2\colon F_0\otimes_{E_0}\mathsf X\to\mathsf X$ and
an ordinary map $\tilde v\colon\mathsf X\to F_0\otimes_{E_0}\mathsf X$
whose stable class satisfies
$\psi_1\underline{\tilde v}=\psi_2\underline{\tilde v}=1_{\mathsf X}$. Set
\[
 \Lambda=\begin{pmatrix}E_0&0\\F_0&E_0\end{pmatrix},
\qquad
 Z=\Bigl(\mathsf X,\ \frac{F_0\otimes_{E_0}\mathsf X\ \oplus\ E_0p}
 {\{(\tilde v(\mathsf x),-j(\mathsf x)):\mathsf x\in\mathsf X\}},\ \alpha\Bigr),
\]
where $\alpha$ is induced by the inclusion of the first summand,
$\alpha(y)=[(y,0)]$ for $y\in F_0\otimes_{E_0}\mathsf X$.
\end{Exm}

By \cite[Section~6.1]{HC}, in the notation of the example above, $\Lambda$ is $1$-Gorenstein and $Z$ is a nonprojective Gorenstein projective left $\Lambda$-module. The computation of $H^\bullet\Hom_\Lambda(P_Z^\bullet,Z)$ preceding \cite[Remark~6.1]{HC}, for the complete resolution $P_Z^\bullet$, gives
\[
 \T(Z,Z[i])\simeq
 \begin{cases}
   K,&i=-1,0,\\
   0,&i\notin\{-1,0\}.
 \end{cases}
\]
Since $\T(Z,Z)\simeq K$, deleting projective summands makes $Z$ indecomposable with the same support. Thus $(\Lambda,Z)$ satisfies the hypotheses of Theorem~\ref{theo:general}.

\section{Derived and singular equivalences}\label{sec:compare}

In this section we apply the previous results to the invariance of derived
delooping levels under derived equivalences and singular equivalences of
Morita type with level. We first treat stable functors in general and then specialize to
the two cases.


Let $A$ and $B$ be Artin algebras and $\mathbb F$ an additive functor $\St A\to\St B$. We fix a representative of each $\mathbb FX$ in $\Mod B$
and use it in every short exact sequence below.

The next lemma shows that if $\mathbb F$ sends short exact sequences over $A$ to
short exact sequences over $B$ up to projective summands, then it sends a
resolution of $X$ in degree $k$ to one of $\mathbb FX$.

\begin{Lem}\label{lem:transfer}
Suppose that for every short exact sequence $0\to U\to V\to W\to0$
in $\Mod A$ there is a short exact sequence in $\Mod B$
\[
            0\lra \mathbb FU\lra V'\lra \mathbb FW\lra0
            \quad\text{with}\quad V'\simeqs \mathbb FV .
\]
Then $\delta_k^B(\mathbb FX)\leq\delta_k^A(X)$ for all $X\in\Mod A$ and $k\geq1$.
\end{Lem}
\begin{proof}
Apply the condition to $0\to\Omega_A X\to P\to X\to0$ with $P$
projective. Since $\mathbb FP$ is zero in $\St B$, the middle term of the
resulting sequence is projective. Comparing with a projective cover
of $\mathbb FX$ gives $\mathbb F(\Omega_A X)\simeqs\Omega_B(\mathbb FX)$ for each $X$.

Suppose $\delta_k^A(X)=m<\infty$. With the notation of
Definition~\ref{def:res}, write the resolution as short exact sequences
$0\to C_{i+1}\to D_i\to C_i\to0$, where $C_0=X$ and $C_{i+1}=\ker(D_i\to C_i)$.
For $i<m$ take the corresponding sequences
$0\to \mathbb FC_{i+1}\to D_i'\to \mathbb FC_i\to0$ and set $D_m'=\mathbb FD_m$.
The fixed representatives allow us to join these sequences at the
common terms $\mathbb FC_i$. Since $\mathbb F$ preserves split monomorphisms,
the stable isomorphism above gives
\[
 \Omega_B^{m-i}D_i'\simeqs \mathbb F(\Omega_A^{m-i}D_i)
      \summ \mathbb F(\Omega_A^{m+k}L_i)\simeqs\Omega_B^{m+k}\mathbb F(L_i).
\]
This is the required resolution in degree $k$.
\end{proof}

If $\mathbb F$ is exact and preserves projectives, the inequality follows
from \cite[Proposition~4.8]{WWLC}. In the setting of exact categories, it is the
case $c=0$ of \cite[Theorem~3.13]{GLZ}.

The following result relates the derived delooping levels of two algebras
$A$ and $B$ through a pair of stable functors.

\begin{Prop}\label{prop:pair}
Suppose that $\mathbb F:\St A\to\St B$ and $\mathbb G:\St B\to\St A$ satisfy the
hypothesis of Lemma~\ref{lem:transfer} in their respective directions. Suppose further that
$\mathbb G\mathbb F(X)\simeqs\Omega_A^sX$ and $\mathbb F\mathbb G(Y)\simeqs\Omega_B^sY$ for some
fixed $s\geq0$ and all $X\in\Mod A$, $Y\in\Mod B$. Then the following hold.

$(1)$ $ \delta_k^A(X)\leq s+\delta_{k+s}^B(\mathbb FX)$ and
$\delta_k^B(Y)\leq s+\delta_{k+s}^A(\mathbb GY)$, for all $X\in\Mod A$,
$Y\in\Mod B$ and $k\geq1$.

$(2)$ $d_k(A)<\infty$ if and only if $d_k(B)<\infty$, for each $k\geq1$.

$(3)$ $\sup_{k\geq1}g_k(A)<\infty$ if and only if
$\sup_{k\geq1}g_k(B)<\infty$. In this case
\[
 \Bigl|\sup_{k\geq1}g_k(A)-\sup_{k\geq1}g_k(B)\Bigr|\leq s .
\]
\end{Prop}
\begin{proof}
(1) By Lemma~\ref{lem:syz} with $t=s$,
$\delta_k^A(X)\leq s+\delta_{k+s}^A(\Omega_A^sX)$. Since
$\mathbb G\mathbb FX\simeqs\Omega_A^sX$ and $\delta_{k+s}^A$ is
invariant under stable isomorphisms (Lemma~\ref{lem:bsc}(1)), the
right-hand side equals $s+\delta_{k+s}^A(\mathbb G\mathbb FX)$, and
Lemma~\ref{lem:transfer} applied to $\mathbb G$ in degree $k+s$ bounds
this by $s+\delta_{k+s}^B(\mathbb FX)$. The second inequality is
obtained in the same way from $\mathbb F\mathbb GY\simeqs\Omega_B^sY$,
using Lemma~\ref{lem:transfer} for $\mathbb F$ in degree $k+s$.

(2) Suppose that $d_k(A)<\infty$. Since $d_1(A)\leq d_k(A)$ by
Lemma~\ref{lem:bsc}(2), Theorem~\ref{main:raise} gives $g_j(A)<\infty$
for every $j\geq1$, in particular for $j=k+s$. Let $S$ be a simple
right $B$-module. By (1),
\[
 \delta_k^B(S)\leq s+\delta_{k+s}^A(\mathbb GS)
                 \leq s+g_{k+s}(A)<\infty .
\]
Taking the supremum over the simple modules $S$ gives
$d_k(B)\leq s+g_{k+s}(A)<\infty$. Interchanging $A$ and $B$ gives the
converse.

(3) Taking the supremum over $X\in\Mod A$ in the first inequality of (1)
gives $g_k(A)\leq s+g_{k+s}(B)$ for every $k\geq1$, hence
\[
 \sup_{k\geq1}g_k(A)\leq s+\sup_{k\geq1}g_{k+s}(B)
                       \leq s+\sup_{j\geq1}g_j(B).
\]
Interchanging $A$ and $B$ gives the reverse inequality. Thus the two
suprema are finite or infinite simultaneously, and if both are finite
they differ by at most $s$.
\end{proof}

\begin{Rem}\label{rem:same}
For $d_k$ the two levels can be compared without a shift in degree, at
the cost of a factor. Let $h_B$ be the least positive integer with
$(\rad B)^{h_B}=0$, and suppose that $d_k(B)<\infty$ for the given $k$.
Then $d_1(B)\le d_k(B)<\infty$, so $b_B=g_1(B)$ is finite by
Corollary~\ref{cor:loewy}, and
\[
 d_k(A)\leq g_k(A)\leq s+g_{k+s}(B)
   \leq s-1+h_B(b_B+2)^s\bigl(d_k(B)+1\bigr),
\]
and the same inequality holds with $A$ and $B$ interchanged. The factor
comes from the degree shift. Proposition~\ref{prop:pair} relates the
degrees $k$ and $k+s$, and the estimates of Section~\ref{sec:raise} pass
only from a lower degree to a higher one. So the difference
$g_{k+s}(B)-g_k(B)$ is not bounded in terms of $s$ alone. It is only
bounded by a multiple of $g_k(B)+1$. If $d_j(B)=0$ for every $j$, the
estimate gives the uniform bound $d_k(A)\leq s+h_B-1$.

\end{Rem}

We first apply the above result to derived equivalences.


\begin{Theo}\label{th:der}

    Let $A$ and $B$ be derived equivalent Artin algebras. Then the following hold.

    $(1)$ There are an integer $s$ and two stable functors $\mathbb F$ and $\mathbb G$ satisfying the hypotheses of Proposition~\ref{prop:pair}.

$(2)$ $d_k(A)<\infty$ if and only if $d_k(B)<\infty$, for each $k\geq1$.

$(3)$ $\sup_{k\geq1}g_k(A)<\infty$ if and only if
$\sup_{k\geq1}g_k(B)<\infty$. In this case
\[
 \Bigl|\sup_{k\geq1}g_k(A)-\sup_{k\geq1}g_k(B)\Bigr|\leq s .
\]

\end{Theo}

\begin{proof}
It is enough to prove (1), since (2) and (3) follow from (1) and Proposition~\ref{prop:pair}.

Hu and Pan \cite[Section~4.2]{HP} associate to each nonnegative
triangle functor $\Phi$ an additive functor
$\overline\Phi:\St A\to\St B$. Fix the representatives
$\overline\Phi X$ chosen in their construction. By
\cite[Proposition~4.13]{HP}, each short exact sequence
$0\to U\to V\to W\to0$ gives an exact sequence
\[
 0\lra\overline\Phi U\lra\overline\Phi V\oplus P
       \lra\overline\Phi W\oplus Q\lra0
\]
with $P,Q$ projective right $B$-modules. The composite onto $Q$
splits. Its kernel is stably isomorphic to $\overline\Phi V$ and
maps onto $\overline\Phi W$ with kernel $\overline\Phi U$.
Thus $\overline\Phi$ satisfies the condition of Lemma~\ref{lem:transfer}.

Take a triangle equivalence $\Phi:\Db A\to\Db B$ with quasi-inverse
$\Psi$. By Rickard's theorem \cite{Ric}, $\Phi$ restricts to an equivalence
$\Kb{\proj A}\to\Kb{\proj B}$, so $\cpx T=\Psi(B_B)$ and
$\cpx U=\Phi(A_A)$ are bounded complexes of finitely generated
projective modules, and we choose them minimal. By
\cite[Lemma~4.2(1)]{HP}, $\Phi$ is uniformly bounded. This means that
there are integers $p<q$ such that the homology of $\Phi X$ is
concentrated in the interval $[p,q]$, for every $X\in\Mod A$.

Let $w$ be the width of $\cpx T$. Shift $\Psi$ and $\Phi$ in opposite directions, and $\cpx T$ and
$\cpx U$ accordingly, so that $\cpx T$ has its outermost nonzero terms
in degrees $-w$ and $0$. For $X\in\Mod A$,
\[
            H^i(\Phi X)\simeq\Hom_{\Db A}(\cpx T,X[i])=0
                       \qquad (i\notin[0,w]).
\]
We now show that $\cpx U$ itself is concentrated in $[0,w]$.
If its highest nonzero term is $U^b$, then $H^b(\Phi A_A)\ne0$ by minimality,
so $b\leq w$.
If its lowest nonzero term is $U^a$, then $U^a$ is a finitely generated
projective right $B$-module, and a split monomorphism
$U^a\to B^{\oplus p}$ for some $p$ defines a nonzero map
$\cpx U\to B^{\oplus p}[-a]$ in $\Db B$. Indeed, a null homotopy would factor
the split monomorphism through the radical differential $U^a\to U^{a+1}$.
Applying $\Psi$ gives a nonzero map $A_A\to(\cpx T)^{\oplus p}[-a]$.
Thus $H^{-a}(\cpx T)\ne0$, so $a\geq0$.

For $P\in\proj A$, choose $P'$ with $P\oplus P'\simeq A_A^{\oplus n}$.
The minimal projective complexes for $\Phi P$ and $\Phi P'$ have a
direct sum isomorphic to $(\cpx U)^{\oplus n}$. Indeed, a homotopy
equivalence of minimal complexes induces an isomorphism modulo
radicals in each degree and hence is a chain isomorphism.
Thus $\Phi P$ is represented by a complex in degrees $0$ to $w$,
and $\Phi$ is nonnegative.
Similarly, $\Psi'=[-w]\circ\Psi$ sends each projective right $B$-module
to a complex of projective right $A$-modules concentrated in $[0,w]$,
since $\cpx T[-w]$ is concentrated in that interval. For $Y\in\Mod B$
and $i<0$ we have $H^i(\Psi'Y)\simeq\Hom_{\Db B}(\cpx U,Y[i-w])=0$.
Hence $\Psi'$ is also nonnegative.

The two composites of $\Phi$ and $\Psi'$ are isomorphic to $[-w]$.
By \cite[Example~4.7(b), Proposition~4.10 and Theorem~4.11]{HP},
the composites of their stable functors are isomorphic to
$\Omega_A^w$ and $\Omega_B^w$, respectively. Hence the functors $\mathbb F=\overline\Phi$ and $\mathbb G=\overline{\Psi'}$ with $s=w$ satisfy the hypotheses of Proposition~\ref{prop:pair}.
\end{proof}

We note that Theorem~\ref{th:der}(3) recovers
\cite[Proposition~4.15 and Corollary~4.16]{WWC}.



Applying Proposition~\ref{prop:pair} to singular equivalences of Morita type with level, we obtain the following result.

\begin{Theo}\label{th:sing}
    Let $A$ and $B$ be finite-dimensional algebras over a field $K$ which are related by a singular equivalence of Morita type with level $\ell$. Then the following hold.    
$(1)$ $d_k(A)<\infty$ if and only if $d_k(B)<\infty$, for each $k\geq 1$.

$(2)$ $\sup_{k\geq1}g_k(A)<\infty$ if and only if
$\sup_{k\geq1}g_k(B)<\infty$. In this case
\[
 \Bigl|\sup_{k\geq1}g_k(A)-\sup_{k\geq1}g_k(B)\Bigr|\leq \ell .
\]

\end{Theo}

\begin{proof}
It suffices to find two functors $\mathbb F$ and $\mathbb G$ with $s=\ell$ satisfying the hypotheses of Proposition~\ref{prop:pair}.

Since there is a singular equivalence of Morita type with level $\ell$ between $A$ and $B$, there are an
$A$-$B$-bimodule $M$ and a $B$-$A$-bimodule $N$, finitely generated and
projective on each side such that
\[
 M\otimes_B N\simeqs\Omega_{A^e}^{\ell}A,\qquad
 N\otimes_A M\simeqs\Omega_{B^e}^{\ell}B
\]
in the stable categories of left $A^e$-modules and left $B^e$-modules,
respectively. Consider functors
\[
        \mathbb F=-\otimes_A M:\Mod A\longrightarrow\Mod B,\qquad
        \mathbb G=-\otimes_B N:\Mod B\longrightarrow\Mod A .
\]
Since both bimodules $M$ and $N$ are finitely generated and
projective on each side, both functors are exact and preserve
projectives, and hence give stable functors, still denoted by $\mathbb F$ and $\mathbb G$, satisfying the hypothesis of
Lemma~\ref{lem:transfer}. 
It remains to identify the two composites. Here the level $\ell$ enters.

For $Y\in\Mod B$, apply $Y\otimes_B-$ to a projective $B$-$B$-bimodule
resolution of $B$. The augmented complex is split exact as a complex of
left $B$-modules. Moreover,
$Y\otimes_B(B\otimes_K B)\simeq Y\otimes_K B$
is free as a right $B$-module. Thus tensoring gives a projective
resolution of $Y$ and sends projective bimodule summands to projective
right $B$-modules. It follows that
\[
     \mathbb F\mathbb GY\simeq Y\otimes_B(N\otimes_A M)
         \simeqs Y\otimes_B\Omega_{B^e}^{\ell}B
         \simeqs\Omega_B^\ell Y .
\]
The same argument gives $\mathbb G\mathbb FX\simeqs\Omega_A^\ell X$.
\end{proof}

When $\ell=0$, the two inequalities applied to $Y$ and $\mathbb GY$ give
$\delta_k^B(Y)\leq\delta_k^A(\mathbb GY)\leq\delta_k^B(\mathbb F\mathbb GY)=\delta_k^B(Y)$.
This equality also follows from \cite[Proposition~4.8]{WWLC}.


The estimate of Proposition~\ref{prop:pair} carries an additive term $s$.
The level in degree $k$ on one side is compared with the level in degree
$k+s$ on the other. The next example shows that neither the additive term
nor the shift can be reduced.


We use the algebra $KQ/J^2$ of the quiver which is a line of $n$ arrows
closed by one more arrow to a cycle (Lemma~\ref{lem:cycle}). All its simple
modules have infinite projective dimension, and restriction to the line, of
finite global dimension, gives the lower bound in Lemma~\ref{lem:cycle}.
This is the pattern of the computation of Xu and Zhang
\cite[Theorem~II and Corollary~4.5]{XZ} for ordinary and relative
$k$-delooping levels.

The first lemma identifies the level with the projective dimension when
the latter is large enough.

\begin{Lem}\label{lem:pd}
Let $\Lambda$ be an Artin algebra of finite global dimension $d$.
Let $r\geq1$ and $U\in\Mod\Lambda$. If $\pd_\Lambda U>d-r$, then
$\delta_r^\Lambda(U)=\pd_\Lambda U$.
\end{Lem}
\begin{proof}
Let $p=\pd_\Lambda U$. A projective resolution of $U$ gives
$m=\delta_r^\Lambda(U)\leq p$. In a resolution of length $m$ in
degree $r$, we have $\Omega^{m-i}D_i\summ\Omega^{m+r}L_i$. Since $\pd_\Lambda L_i\leq d$, dimension shifting gives
$\pd_\Lambda\Omega^{m-i}D_i\leq\max\{0,d-m-r\}$, hence
$\pd_\Lambda D_i\leq m-i+\max\{0,d-m-r\}$. Write the resolution as short exact sequences $0\to K_{i+1}\to D_i\to K_i\to0$
with $K_0=U$. Induction on $i$ therefore gives
\[
 p\leq\max_{0\leq i\leq m}\{\pd_\Lambda D_i+i\}\leq\max\{m,d-r\}.
\]
Since $p>d-r$, we get $p=m$.
\end{proof}

The second lemma records the levels of the simple modules over the cycle
algebra used below.

\begin{Lem}\label{lem:cycle}
Let $n\geq3$, let $K$ be a field, and let $A=KQ/J^2$, where $J$ is the
arrow ideal of $KQ$ and $Q$ is the quiver
\[
  1\longrightarrow 2\longrightarrow\cdots\longrightarrow n\rightleftarrows 0 .
\]
We multiply paths in the order in which they are traversed. Write $e_i$
for the idempotent at $i$ and $S_i$ for the simple right $A$-module at
$i$. Then, for $1\leq i\leq n$ and $r\geq1$,
\[
          \delta_r^A(S_i)=
           \begin{cases}
             0, & 1\leq r<i,\\
             n-i,& r\geq i .
           \end{cases}
\]
\end{Lem}
\begin{proof}
Since $J^2=0$, the radical of the projective right module $e_iA$ is the
simple module at the head of the arrow starting at $i$, so
\[
 \Omega_A S_i\simeq S_{i+1}\quad(1\leq i<n),\qquad
 \Omega_A S_n\simeq S_0,\qquad \Omega_A S_0\simeq S_n .
\]
Thus every simple right $A$-module has infinite projective dimension and
represents a nonzero object of $\Dsg{A}$. Since
$\Omega_A^2S_n\simeq S_n$ and $\Omega_A^2S_0\simeq S_0$, each of $S_n$ and
$S_0$ is stably isomorphic to its own syzygy of every order, so
$\delta_r^A(S_n)=\delta_r^A(S_0)=0$ for $r\geq1$.

If $1\leq r<i$, then $S_i\simeq\Omega_A^r S_{i-r}$, hence
$\delta_r^A(S_i)=0$. For all $r\geq1$ the equality
$\Omega_A^{n-i}S_i\simeq S_n$ and Lemma~\ref{lem:syz} give
\[
       \delta_r^A(S_i)\leq n-i+\delta_{r+n-i}^A(S_n)=n-i.
\]
For the lower bound let $r\geq i$ and put $e=e_1+\cdots+e_n$,
$\Lambda=eAe$. Since all paths of length two vanish, $\Lambda$ is the
radical square zero algebra on the line from $1$ to $n$. The functor
$X\mapsto Xe\simeq X\otimes_A Ae$ is exact since $Ae$ is projective as a
left $A$-module. The arrow $0\to n$ gives
$Ae\simeq\Lambda\oplus S_ne$ as right $\Lambda$-modules. Since $S_ne$
is projective over $\Lambda$, the functor also preserves projectives.
The minimal projective resolution of $S_i e$ follows the line from $i$ to
$n$. Hence $\pd_\Lambda(S_i e)=n-i$ and $\gd\Lambda=n-1$. For $r\geq i$
we have $n-i>(n-1)-r$, so Lemmas~\ref{lem:pd}
and~\ref{lem:transfer} give
\[
                n-i=\delta_r^\Lambda(S_i e)\leq\delta_r^A(S_i).
\]
Together with the upper bound this proves the formula.
\end{proof}

\begin{Exm}\label{ex:shift}
In Proposition~\ref{prop:pair}(1) the integer $s$ plays two roles. It is
the shift of the degree, from $k$ to $k+s$, and it is the additive term.
The example separates the two roles and shows that neither can be reduced.

Fix $k,\ell,t\geq1$ and let $A$ be the algebra of Lemma~\ref{lem:cycle}
with $n=k+\ell+t$. By that lemma, $\delta_k^A(S_k)=n-k=\ell+t$.
Take $M=A$ and $N=\Omega_{A^e}^{\ell}A$.
A projective bimodule resolution of $A$ splits on each side,
so $N$ is projective on each side. The pair $(M,N)$ defines a
singular equivalence of Morita type with level $\ell$ from $A$ to
itself. Since $M=A$, the functor in the other direction is
$\mathbb F=-\otimes_A A$, the identity, and only the inequality for
$\mathbb G$ is used below. For $\mathbb G=-\otimes_A N$ we have
$\mathbb GS_k\simeqs\Omega_A^\ell S_k\simeq S_{k+\ell}$, so
Lemma~\ref{lem:cycle} gives
\[
 \delta_{k+\ell}^A(\mathbb GS_k)=t,\qquad
 \delta_{k+h}^A(\mathbb GS_k)=0\quad(0\leq h<\ell).
\]
First consider the additive term. Raise the degree by $\ell$ and allow the
additive term to be an arbitrary number $c$, that is, ask for
$\delta_k^A(Y)\leq c+\delta_{k+\ell}^A(\mathbb GY)$. Since
$\delta_k^A(S_k)=\ell+t$ and $\delta_{k+\ell}^A(\mathbb GS_k)=t$, the
estimate forces $c\geq\ell$. At $c=\ell$, that is at $s=\ell$ in
Proposition~\ref{prop:pair}(1), the inequality is an equality for $Y=S_k$.
So with the shift fixed at $\ell$ the least admissible additive term is
$\ell$, the level of the functor.

Now consider the shift itself. The right-hand side of
Proposition~\ref{prop:pair}(1) involves degree $k+s$, so lowering the
shift to $h<\ell$ means evaluating at degree $k+h$. The display gives
$\delta_{k+h}^A(\mathbb GS_k)=0$, hence
$\delta_k^A(S_k)=\ell+t>h=h+\delta_{k+h}^A(\mathbb GS_k)$, even when the
additive term is taken as large as the shift. At $h=0$ the two levels at
degree $k$ are $\ell+t$ and $0$. Since $t$ is unbounded while $k$ and
$\ell$ are fixed, no estimate
$\delta_k^A(Y)\leq C+\delta_k^A(\mathbb GY)$ with $C$ depending only on
$k$ and $\ell$ can hold.

It remains to show that $\ell$ belongs to $\mathbb G$ and not to the pair
chosen above. That is, no other pair inducing $\mathbb G$ has smaller
level. The identity bimodules on $A$ form a singular equivalence of Morita
type of level $0$ and induce the identity functor, so level $0$ occurs. It
remains to exclude a pair of level $h$ with $h<\ell$.

Suppose that $\mathbb G$ is also induced by a pair of level $h$, that is,
$\mathbb G\mathbb F'\simeqs\Omega_A^h$ and $\mathbb F'\mathbb G\simeqs
\Omega_A^h$ for some stable functor $\mathbb F'$. These are the
hypotheses of Proposition~\ref{prop:pair} with $s=h$, and item (1) applied
to $Y=S_k$ gives
\[
 \ell+t=\delta_k^A(S_k)\ \leq\ h+\delta_{k+h}^A(\mathbb GS_k).
\]
If $h<\ell$, then $k+h<k+\ell$, and since $\mathbb GS_k\simeqs S_{k+\ell}$
Lemma~\ref{lem:cycle} gives $\delta_{k+h}^A(\mathbb GS_k)=0$. The display
then reduces to $\ell+t\leq h$. Fixing $\ell$ and $h$ and taking
$t>h-\ell$ contradicts this. Hence every pair inducing $\mathbb G$ has
level at least $\ell$, while the pair exhibited above has level exactly
$\ell$. The least level of $\mathbb G$ is $\ell$, and the additive term in
the estimate is intrinsic to $\mathbb G$ and does not depend on the pair.
\end{Exm}

\end{document}